\documentclass[reqno, 12pt]{amsart}
\usepackage{dsfont}
\usepackage{amssymb}
\usepackage{mathrsfs}
\usepackage{graphicx}
\usepackage{enumitem}
\usepackage{comment}
\usepackage[backend=biber, style=alphabetic, url=false]{biblatex}
\usepackage[pdfstartview=FitH, pdfborder={0 0 0}, colorlinks=true, citecolor=blue, linkcolor=blue]{hyperref}
\usepackage{aliascnt}

\theoremstyle{plain}
\newtheorem{theorem}{Theorem}[section]

\newaliascnt{conjecture}{theorem}

\aliascntresetthe{conjecture}

\newaliascnt{corollary}{theorem}

\aliascntresetthe{corollary}

\newaliascnt{lemma}{theorem}
\newtheorem{lemma}[lemma]{Lemma}
\aliascntresetthe{lemma}

\newaliascnt{fact}{theorem}

\aliascntresetthe{fact}

\newaliascnt{claim}{theorem}

\aliascntresetthe{claim}

\newaliascnt{proposition}{theorem}
\newtheorem{proposition}[proposition]{Proposition}
\aliascntresetthe{proposition}

\theoremstyle{definition}

\newaliascnt{definition}{theorem}

\aliascntresetthe{definition}

\newaliascnt{example}{theorem}

\aliascntresetthe{example}

\theoremstyle{remark}

\newaliascnt{remark}{theorem}

\aliascntresetthe{remark}

\numberwithin{equation}{section}
\newcommand{\R}{\mathbb R}
\newcommand{\T}{\mathbb T}
\newcommand{\eps}{\varepsilon}
\newcommand{\spt}{\operatorname{spt}}
\newcommand{\Int}{\operatorname{int}}
\newcommand{\Mcal}{M}
\newcommand{\dd}{\,dS}
\newcommand{\ind}{\mathbf 1}
\DeclareMathOperator{\diver}{div}
\DeclareMathOperator{\tr}{tr}
\DeclareMathOperator{\hes}{Hess}
\DeclareMathOperator{\Ric}{Ric}
\hypersetup{pdftitle={On Gromov's slab conjecture for periodic mean convex domains},urlcolor=blue}
\AtBeginBibliography{\setlength{\emergencystretch}{2em}}

\defbibheading{bibliography}[\refname]{\section*{#1}}
\begin{document}
\lefthyphenmin=2 \righthyphenmin=3\relax
\title[On Gromov's slab conjecture]{On Gromov's slab conjecture for\\periodic mean convex domains}
\author{Jian Chen}
\address{School of Mathematical Sciences, Laboratory of Mathematics and Complex Systems, Beijing Normal University, Beijing 100875, P. R. China}
\email{jch@mail.bnu.edu.cn}

\author{Nanhao Gao}
\address{Department of Mathematics, Graduate School of Science, The University of Osaka, Toyonaka, Osaka 560-0043, Japan}
\email{gao.nanhao.2mf@ecs.osaka-u.ac.jp}

\author{Jian Ge}
\address{School of Mathematical Sciences, Laboratory of Mathematics and Complex Systems, Beijing Normal University, Beijing 100875, P. R. China}
\email{jge@bnu.edu.cn}
\thanks{NSFC 12371049 and the Fundamental Research Funds for the Central Universities.}

\begin{abstract}
	In this note, we prove that a smooth mean convex domain $X\subset\R^n$, $n\ge 3$, with disconnected boundary is a slab if each connected component of $\partial X$ admits $n-3$ linearly independent periods. The periods may vary from one component to another. The same conclusion holds if $X$ and one connected component of $\partial X$ each admit $n-3$ linearly independent periods.
\end{abstract}
\maketitle

\section{Introduction}\label{sec:intro}
Let $X$ be a smooth mean convex domain in $\R^n$ with disconnected boundary. In dimension three, it is classical that $X$ is a slab between two parallel planes, cf.~\cite[3179]{G19}. Gromov's slab conjecture \cite[Conjecture~3.4]{G19} asserts that the same holds in higher dimensions if $X$ admits $n-3$ linearly independent periods.

The following example disproves the conjecture for $n\ge 4$. Recall that a catenoid in $\R^4$ has finite height, cf. \cite{Ge}. We stack translates of the catenoid along its axis with the waists at heights $jT$, $j\in\mathbb Z$, where $T$ is larger than its height. They form the minimal boundary of the domain containing the axis. Translation by $T$ preserves the domain and takes each boundary component to the next one. Taking the product with $\R^{n-4}$ gives the desired example.

In this example every boundary component has an infinite orbit. In this note, we show that one finite orbit suffices for rigidity. In fact, we prove the following theorem.
\begin{theorem}\label{thm:main}
	Let $X\subset\R^n$, $n\ge 3$, be a smooth mean convex domain with disconnected boundary. Assume that one of the following holds.
	\begin{enumerate}[label=\textup{(\roman*)},leftmargin=*,itemsep=2pt]
		\item Each component of $\partial X$ has $n-3$ independent periods.
		\item The domain $X$ and some component of $\partial X$ each have $n-3$ independent periods.
	\end{enumerate}
	The periods need not be the same. Then there exist $a<b$ and a unit vector $e$ perpendicular to all the given periods such that
	\begin{equation*}
		X=\{x\in\R^n\mid a<\langle x,e\rangle<b\}.
	\end{equation*}
\end{theorem}

Indeed, the stabilizer of a component with finite orbit has finite index in the lattice of periods and hence the same rank. In particular, \textup{(ii)} proves Gromov's slab conjecture when $\partial X$ has only finitely many connected components.

By a domain we mean a connected open set. A smooth domain has a closed, smoothly embedded boundary and lies locally on one side of it. We take $H=\diver_{\partial X}\nu_{\rm out}$, so mean convexity means $H\ge 0$. A vector $p$ is a period of $E$ if $E+p=E$. Independence is over $\R$.

To explain the idea of the proof, suppose that $\partial X$ has just two components with $n-3$ common independent periods. A natural approach is to minimize area between them. If the minimizer is smooth and a theorem of Bernstein type applies, we obtain a separating hyperplane. The two components of $\R^n\setminus X$ then lie in opposite halfspaces. By mean convexity and periodicity, each must itself be a halfspace, as we show in \autoref{lem:halfspace}.

Already in $\R^8$, however, an area minimizer may be singular \cite{BDG}, and even a smooth one need not be flat \cite{HS}. We work with smooth graphs of prescribed mean curvature in one higher dimension. Prescribing heights $-L$ and $L$ on the two boundary components forces the middle part of the graph to have area at least $cL$ over a fixed compact set. If no separating hyperplane exists, a divergence argument bounds the average norm of the second fundamental form on this part away from zero. A weighted version of the same argument, together with the cubic volume growth of the quotient $\R^3\times\T^{n-3}$, shows that this average tends to zero.

In \autoref{sec:barriers}, we reduce the general case to the existence of a hyperplane. We find one in \autoref{sec:planeproof} using the curvature estimate of \autoref{sec:weighted}.

\enlargethispage{3.5\baselineskip}
\section*{AI Disclosure}
Nanhao Gao proposed using area minimization to find a separating hyperplane in low dimensions. ChatGPT suggested a proof in higher dimensions, which we completed and verified.

\section{Proof of the main theorem}\label{sec:barriers}
In this section, we prove \autoref{thm:main} assuming \autoref{prop:plane}. Since the periods may be different, we need to consider the closure of a union of translates. For this purpose we first recall a maximum principle of White \cite{White}.

A closed subset $Z$ of a flat $n$-manifold is called an $(n-1,0)$-set if, whenever $\psi$ is $C^2$ and $\psi|_Z$ has a local maximum at $p$, the sum of the smallest $n-1$ eigenvalues of $\hes\psi(p)$ is nonpositive.
\begin{lemma}\label{lem:barrier}
	A smooth closed region with outward mean curvature $H\le 0$ is an $(n-1,0)$-set. The closure of any union of $(n-1,0)$-sets is again an $(n-1,0)$-set. If an $(n-1,0)$-set $Z$ lies in a smooth closed region $U$ with connected boundary and $H_{\partial U}\ge 0$, then
	\begin{equation*}
		Z\cap\partial U\ne\varnothing\quad\Longrightarrow\quad\partial U\subset Z.
	\end{equation*}
\end{lemma}
\begin{proof}
	At a boundary maximum on a smooth closed region $D$, the outward normal derivative of $\psi$ is nonnegative. Hence
	\begin{equation*}
		\tr_{T_p\partial D}\hes\psi
		=\Delta_{\partial D}\psi+H_{\partial D}\,\partial_{\nu_{\rm out}}\psi\le 0.
	\end{equation*}
	At an interior maximum the assertion is immediate. Finite unions preserve the defining property. Taking increasing finite unions whose union is dense in the given union, we obtain the closure assertion by \cite[Theorem~3.1]{White}. The last assertion is White's strong barrier principle \cite[Theorem~7.3]{White}.
\end{proof}

For later use, we observe that at such a maximum, if $D\psi(p)\ne 0$, then
\begin{equation}\label{eq:barrier}
	\tr_{D\psi(p)^\perp}\hes\psi(p)\le 0.
\end{equation}
Indeed, apply the definition to $\psi+s(\psi-\psi(p))^2$ for $s>0$. The added Hessian at $p$ is $2s\,D\psi\otimes D\psi$. As $s\to\infty$, the hyperplanes minimizing the trace converge to $D\psi(p)^\perp$, and the trace of $\hes\psi(p)$ on each of them is nonpositive.

Let $\pi\colon\R^n\to N=\R^3\times\T^{n-3}$ be the quotient by a lattice of rank $n-3$. We will prove the following proposition in \autoref{sec:planeproof}.
\begin{proposition}\label{prop:plane}
	Let $\Omega\subset N$ be a domain with disconnected boundary. If $N\setminus\Omega$ is an $(n-1,0)$-set and is the closure of its interior, then $\pi^{-1}(\overline\Omega)$ contains an affine hyperplane.
\end{proposition}

We now explain how to use the hyperplane in \autoref{prop:plane}.
\begin{lemma}\label{lem:halfspace}
	Let $Z$ be a smooth closed region in $(\R^2\times\T^{n-3})\times\R$ with nonempty connected boundary and $H_{\partial Z}\le 0$. If the last coordinate $t$ is bounded below on $Z$, then $Z=\{t\ge t_0\}$ for some $t_0$.
\end{lemma}
\begin{proof}
	Project $Z$ onto the Euclidean factor $\R^3$, retaining the coordinate $t$. The image $Y$ is closed by compactness of the torus. We claim that $Y$ is a $(2,0)$-set. Suppose a test function on $\R^3$ has a local maximum on $Y$ and its Hessian has eigenvalues $\lambda_1\le\lambda_2\le\lambda_3$ there. Its lift has a local maximum on $Z$ and gains $n-3$ zero eigenvalues. If $\lambda_1+\lambda_2>0$, then $\lambda_3>0$ and the sum of the smallest $n-1$ eigenvalues upstairs is $\lambda_1+\lambda_2>0$, contrary to \autoref{lem:barrier}.

	Put $t_0=\inf_Z t$. By White's version \cite[Corollary~7.4]{White} of the halfspace theorem of Hoffman and Meeks \cite[Theorem~1]{HM}, $Y$ contains the plane $t=t_0$. In particular, $Z$ meets the slice $S=\{t=t_0\}$. Applying \autoref{lem:barrier} to $Z\subset\{t\ge t_0\}$ gives $S\subset Z$, hence $S\subset\partial Z$. The slice is closed and, by equality of dimensions, open in $\partial Z$. Thus $\partial Z=S$, and $Z=\{t\ge t_0\}$.
\end{proof}

We now return to the domain $X$. Each component $\Sigma$ of $\partial X$ separates $\R^n$. Otherwise a short normal segment could be completed to a loop meeting $\Sigma$ transversely just once. The inverse image of $\Sigma$ under a transverse spanning disk would then be a compact one-manifold with a single boundary point. There are at most two complementary components, since the two local sides continue along the connected hypersurface.

Let $D_\Sigma$ be the closure of the side opposite $X$. Its interior is connected, $D_\Sigma\cap X=\varnothing$, and $H_{\partial D_\Sigma}\le 0$. We call $D_\Sigma$ a closed side of $X$. Distinct closed sides are disjoint. Indeed, every other boundary component lies on the $X$ side of $\Sigma$, and the same argument applies with the components interchanged. The sides are locally finite. If $D_\Sigma$ meets a compact set $K$, then $\Sigma$ meets the convex hull of $K$ and a fixed point of $X$. This hull meets only finitely many components of the closed embedded hypersurface $\partial X$. Finally, twice any period of $\Sigma$ preserves both sides.

For the next lemma we need only the periods of one side.
\begin{lemma}\label{lem:orbit}
	Let $D$ be the closure of one side of a smooth, connected, properly embedded hypersurface in $\R^n$, with $H_{\partial D}\le 0$. Suppose $D$ is invariant under a lattice $G$ of rank $n-3$. For another such region $E$, with no periodicity assumption, let
	\begin{equation*}
		C=\overline{\bigcup_{\lambda\in G}(E+\lambda)}.
	\end{equation*}
	If $D\cap C=\varnothing$, then $D$ is a halfspace. In particular, $D$ meets every translate of itself.
\end{lemma}
\begin{proof}
	In $N=\R^n/G$, the images of $D$ and $C$ are disjoint closed $(n-1,0)$-sets by \autoref{lem:barrier}. Each is the closure of its interior. Choose a path $\gamma$ from the first set to the second. Let $t$ be its first hitting time of the second set and $s<t$ its last visit to the first set before $t$. Then $\gamma((s,t))$ lies in a component $\Omega$ of their complement. Thus $\partial\Omega$ meets both sets and is contained in their union, so it is disconnected.

	The complement of $\Omega$ is still an $(n-1,0)$-set. At a boundary point we may restrict a test function to the original union, and at an interior point the condition is automatic. The complement is also the closure of its interior. By \autoref{prop:plane} there is an affine hyperplane $P$ in the lift of $\overline\Omega$. It misses $\Int D$, which is connected. Thus $D$ lies in a closed halfspace bounded by $P$. Every element of $G$ is parallel to $P$, since otherwise its integer multiples would move an interior point to both sides of $P$. The height normal to $P$ descends to $N$. Applying \autoref{lem:halfspace} to $D/G$ and lifting proves the first assertion.

	If $E=D+p$ were disjoint from $D$, then $C=E$ by $G$-invariance. The first assertion would make $D$ a halfspace disjoint from one of its translates, which is impossible.
\end{proof}

We now show how to deal with the case where the closure of the translates of one side meets the other.

\begin{proof}[Proof of \autoref{thm:main}]
	In case \textup{(i)}, choose distinct closed sides $D,E$ with period lattices $G,G'$, respectively, doubling the given periods if necessary. Define $C$ as in \autoref{lem:orbit}. If $C$ misses $D$, the lemma gives the conclusion for $D$.

	Suppose $C$ meets $D$. Each $E+\lambda$, $\lambda\in G$, misses $D$, so $C\subset\R^n\setminus\Int D$. This last region has connected boundary and outward mean curvature at least zero. By \autoref{lem:barrier}, $\partial D\subset C$. Consequently $\Int D$ is a component of $\R^n\setminus C$.

	Since translations commute, $G'$ preserves $C$. For $\lambda\in G'$, the interiors of $D$ and $D+\lambda$ are therefore either equal or disjoint. In the latter case their closures meet by \autoref{lem:orbit}. Applying \autoref{lem:barrier} to each region in the complement of the other's interior gives $\partial D=\partial(D+\lambda)$. The two regions must then be opposite sides of this hypersurface. This would force $C$ into their common boundary, although $C$ contains $\Int E$. Thus $G'$ preserves $D$. Using $G'$ in \autoref{lem:orbit}, the orbit closure of $E$ is now simply $E$. It follows that $D$ is a halfspace. The choice of $D$ was arbitrary.

	In case \textup{(ii)}, let $D$ correspond to the specified component and let $\Lambda$ be generated by $n-3$ independent periods of $X$. For every $\lambda\in\Lambda$, $D+\lambda$ is a closed side of $X$. By \autoref{lem:orbit} applied with the periods of $D$ itself, it meets $D$ and hence equals $D$. For any other side $E$, the union
	\begin{equation*}
		E_\Lambda=\bigcup_{\lambda\in\Lambda}(E+\lambda)
	\end{equation*}
	is closed by local finiteness and disjoint from $D$. Now \autoref{lem:orbit} with $G=\Lambda$ shows that $D$ is a halfspace.

	The lattice $\Lambda$ is parallel to $\partial D$, and $E_\Lambda$ lies in the opposite open halfspace. Its distinct members are disjoint and locally finite, so $E_\Lambda/\Lambda$ is a smooth closed region with outward mean curvature at most zero. Its boundary is connected, being the image of $\partial E$. By \autoref{lem:halfspace}, its lift $E_\Lambda$ is a halfspace. Each distinct member of the union is both open and closed in $E_\Lambda$ by local finiteness. Thus $E_\Lambda=E$.

	The boundary hyperplanes are disjoint, hence parallel. As a component of their complement with disconnected boundary, $X$ is a slab. All the given periods are parallel to its faces.
\end{proof}

\section{Existence of a hyperplane}\label{sec:planeproof}
In this section, we prove \autoref{prop:plane}. Let $O=N\setminus\overline\Omega$. Suppose every affine hyperplane in $\R^n$ meets $\pi^{-1}(O)$. We first derive an integral inequality from this assumption.

On a smooth graph $\Gamma$ of $h$ in $N\times\R$, the upward unit normal $\nu=(\nu_H,v)$ and the area element $dS$ satisfy
\begin{equation*}
	\nu=v(-Dh,1),\qquad v=(1+|Dh|^2)^{-1/2},\qquad v\dd=dx.
\end{equation*}
We write $A$ for the second fundamental form and $\Gamma_K$ for the portion of $\Gamma$ over $K\subset N$. Derivatives on $N$ and $\Gamma$ are denoted by $D$ and $\nabla$, respectively. We often omit $dS$ in graph integrals.
\begin{lemma}\label{lem:field}
	Suppose every affine hyperplane meets $\pi^{-1}(O)$. For each compact $K\subset N$ there are a compact $K'\supset K$ and a constant $C$ such that
	\begin{equation}\label{eq:field}
		\int_{\Gamma_K}\phi
		\le C\int_{\Gamma_{K'}}\bigl(|\nabla\phi|+|A|\phi\bigr)
	\end{equation}
	for every smooth graph over an open subset of $N\setminus O$ and every nonnegative $\phi\in C_c^1(\Gamma)$.
\end{lemma}
\begin{proof}
	Using the parallel frame on $N$, put $P_\omega=I-\omega\otimes\omega$ for $|\omega|\le 1$. Given $(x,\omega)\in K\times\overline B^n$, we can choose a vector $p$ with $x+P_\omega p\in O$, where translations are taken modulo the lattice. For $|\omega|=1$ this is the hypothesis applied to the hyperplane through a lift of $x$ with normal $\omega$. For $|\omega|<1$ the map $P_\omega$ is invertible.

	Since $O$ is open, the same vector works in a neighborhood of $(x,\omega)$. Choose finitely many such neighborhoods covering $K\times\overline B^n$, with corresponding vectors $p_i$. Take nonnegative smooth functions $\psi_i$ compactly supported in these neighborhoods with $\sum_i\psi_i\ge 1$ on $K\times\overline B^n$. Define
	\begin{equation*}
		X(x,\omega)=\sum_i p_i\int_0^1\psi_i(x-sP_\omega p_i,\omega)\,ds.
	\end{equation*}
	Differentiation along the segments gives, for $x\notin O$,
	\begin{align*}
		\tr(P_\omega D_xX)
		&=\sum_i\bigl(\psi_i(x,\omega)-\psi_i(x-P_\omega p_i,\omega)\bigr)\\
		&\ge \ind_K(x).
	\end{align*}
	Indeed, a nonzero subtracted term would imply $x\in O$.

	Choose $K'$ to contain $K$ and the base projection of $\spt X$. On the graph the horizontal block of the tangential projection is $P_{\nu_H}$. Thus $Y=(X(x,\nu_H),0)^\top$ satisfies
	\begin{equation*}
		|Y|\le C\ind_{K'},\qquad
		\diver_\Gamma Y\ge \ind_K-C\ind_{K'}|A|.
	\end{equation*}
	Here differentiating either $\nu_H$ or the tangential projection contributes at most $C|A|$. Integrating $\diver_\Gamma(\phi Y)$ proves \eqref{eq:field}.
\end{proof}

Next we construct the graphs to which we will apply \eqref{eq:field}. Write $\partial\Omega=Y_-\sqcup Y_+$ with both sets nonempty and closed. Let $r$ be the radius in the $\R^3$ factor and $B_L=\{r<L\}$. Choose $a\in C^\infty(N)$ with $|a|\le 1$ and $a=\pm1$ near $Y_\pm$, respectively. Given $0\le f\le 1$ in $C_c^\infty(N)$ and $0<\eps\le 1$, put
\begin{equation}\label{eq:pmc}
	\Mcal h=\diver_N\frac{Dh}{\sqrt{1+|Dh|^2}},\qquad
	F(x,z)=\eps f(x)\bigl(z/L-a(x)\bigr).
\end{equation}
We will see in \autoref{sec:weighted} why it is important to let $F$ depend on $z$.
\begin{lemma}\label{lem:graphs}
	On $U=\Omega\cap B_L$ there is a smooth solution of $\Mcal h=F(x,h)$ with $|h|\le L$ extending continuously to $Y_\pm\cap B_L$ with values $\pm L$. For every fixed compact $K\subset N$, its graph satisfies
	\begin{equation}\label{eq:area}
		\int_{\Gamma_K}\dd\le C_K L
	\end{equation}
	for all sufficiently large $L$.
\end{lemma}
\begin{proof}
	We first construct barriers. Let $d$ be the distance to $N\setminus\Omega$ and $q(t)=ct/(1+t)$, $c>0$. Suppose a smooth function $\varphi$ touches $q\circ d$ from below at $x\in U$. In the flat cover, choose a nearest point $p$ in the complement and set $e=(x-p)/d(x)$. Comparison with $q(|\,\cdot-p|)$ gives $D\varphi(x)=q'(d(x))e$ and $\hes\varphi(e,e)\le q''(d(x))<0$. For $y$ in the complement near $p$,
	\begin{equation*}
		\varphi(x+y-p)\le q(d(x+y-p))\le q(|x-p|)=\varphi(x).
	\end{equation*}
	Hence \eqref{eq:barrier} gives $\tr_{e^\perp}\hes\varphi(x)\le0$, so $\Mcal\varphi(x)<0$.

	Let $d_\pm=\operatorname{dist}(\cdot,Y_\pm)$. By compactness, for $c$ large the collars $q(d_\pm)<2L$ in $U$ are disjoint, with $d_\pm=d$ and $a=\pm1$ there. By the signs of $F$, the functions
	\begin{equation*}
		\underline h=\max\{-L,L-q(d_+)\},\qquad
		\overline h=\min\{L,-L+q(d_-)\}
	\end{equation*}
	are ordered lower and upper barriers with the prescribed values.

	We apply the standard Perron construction, cf.~\cite[Lemmas~3.1--3.2]{Eichmair}. Since $F_z\ge0$ and $F(x,-L)\le0\le F(x,L)$, comparison holds and preserves the height bound. Extend $F$ constantly in $z$ beyond $[-L,L]$. On sufficiently small embedded balls, Giusti \cite[Theorems~2.3, 3.1 and 3.2]{Giusti} gives Dirichlet solvability for continuous data in this interval and interior gradient estimates. Thus we obtain a smooth solution $\underline h\le h\le\overline h$ without prescribing data on $r=L$.

	For \eqref{eq:area}, take $0\le\xi\in C_c^\infty(N)$ equal to one on $K$. Since $w=h-La$ vanishes on both boundary pieces, $\xi\operatorname{sgn}(w)(|w|-\delta)_+$ has compact support in $U$ for $\delta>0$ and large $L$. Testing with it and using $wF(x,h)\ge0$, $v|Dh|\le1$ and $|w|\le2L$, we get
	\begin{equation*}
		\int_{\{|w|>\delta\}}\xi v\langle Dh,Dw\rangle\,dx\le 2L\int_U|D\xi|\,dx.
	\end{equation*}
	Since $Dw=0$ almost everywhere on $\{w=0\}$ and $v\langle Dh,Dw\rangle\ge v^{-1}-1-L|Da|$, Fatou's lemma yields, as $\delta\downarrow0$,
	\begin{equation*}
		\int_{\Gamma_K}\dd\le\int_U\xi v^{-1}\,dx
		\le\int_U\bigl(\xi+L\xi|Da|+2L|D\xi|\bigr)\,dx.\qedhere
	\end{equation*}
\end{proof}

For the lower bound, consider first a smooth graph $z=h(s,t)$ over $[0,1]\times[-1,1]$ with $h(s,\pm1)=\pm L$. Each section $s=s_0$ passes through every intermediate height. Thus the band $|z|\le L/2$ on the graph projects orthogonally onto $[0,1]\times[-L/2,L/2]$ in the $(s,z)$-plane and has area at least $L$.

\begin{figure}[!ht]
	\centering
	\includegraphics[width=\linewidth]{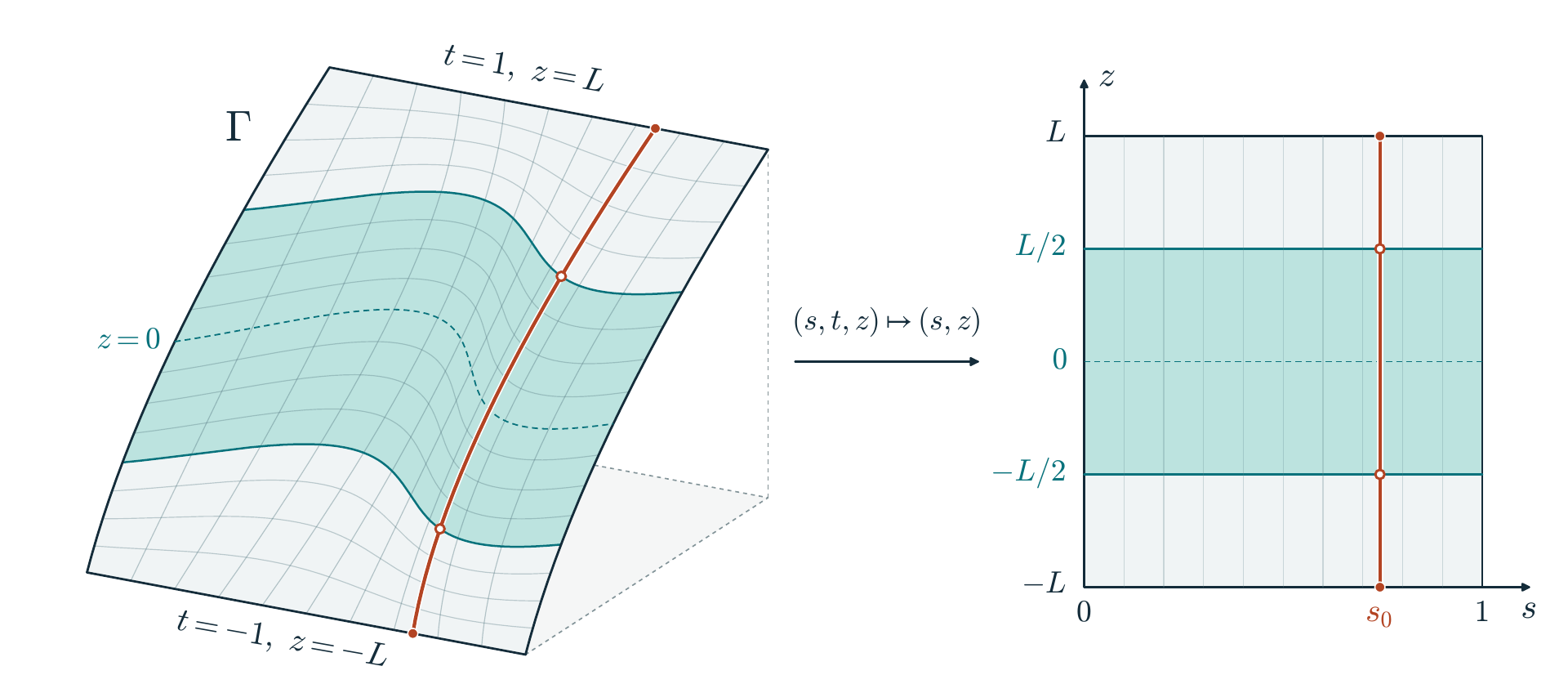}
	\caption{The section $s=s_0$ and its orthogonal projection.}
\end{figure}

For a general domain, we use the $L^1$ Poincar\'e inequality on a chain of balls in place of this projection.
\begin{lemma}\label{lem:mass}
	Fix a nonzero $\theta\in C_c^\infty((-1,1))$ with $0\le\theta\le 1$. There are a compact set $K_0\subset N$ and $c>0$, independent of $f,\eps,L$, such that for all large $L$,
	\begin{equation}\label{eq:mass}
		\int_{\Gamma_{K_0}}\theta(z/L)^3\dd\ge cL.
	\end{equation}
\end{lemma}
\begin{proof}
	Choose small balls centered on $Y_-$ and $Y_+$, each missing the other piece. Both contain an open subset of the exterior since $N\setminus\Omega$ is the closure of its interior. Join the end balls by a finite chain of overlapping balls in $\Omega$, and let $K_0$ be the closure of the union. The function
	\begin{equation*}
		P(x)=\int_{-1}^{h(x)/L}\theta(s)^3\,ds
	\end{equation*}
	extends by constants across the boundary pieces in the end balls since $\theta$ vanishes near both endpoints. The $L^1$ Poincar\'e inequality controls the difference of successive averages by the integral of $|DP|$ on the two balls, with a constant depending on their overlap. At the two ends $P$ takes different values on fixed open sets. Applying the same inequality there and summing gives
	\begin{equation*}
		c\le\int_{K_0\cap\Omega}|DP|\,dx
		=\frac1L\int_{K_0\cap\Omega}\theta(h/L)^3|Dh|\,dx.
	\end{equation*}
	Now $|Dh|\le v^{-1}$ gives \eqref{eq:mass}.
\end{proof}

Since $v\dd=dx$, it is natural to estimate the curvature with respect to $v\dd$. To use \eqref{eq:mass}, we also need an estimate with respect to $dS$.
\begin{lemma}\label{lem:cubic}
	Consider the graphs of \autoref{lem:graphs} with $f$ fixed, $L\to\infty$ and $\eps\to0$. Let $K=\spt f$. If the cutoffs $0\le\chi\le1$ in $C_c^\infty(\Gamma)$ satisfy
	\begin{equation}\label{eq:cutoff}
		\int_\Gamma v\bigl(|\nabla\chi|^3+|\Delta\chi|^{3/2}\bigr)=o(\eps),
	\end{equation}
	then
	\begin{equation}\label{eq:cubic-energy}
		\int_\Gamma v\chi^3\bigl(|A|^3+|\nabla\log v|^3\bigr)=O(\eps)
	\end{equation}
	and
	\begin{equation}\label{eq:unweighted}
		\frac1L\int_\Gamma\chi^3 f|A|\le C\int_{\Gamma_K}v\chi^3+o(1).
	\end{equation}
\end{lemma}

We postpone the proof to \autoref{sec:weighted}. Let us first see how \eqref{eq:cubic-energy} and \eqref{eq:unweighted} imply \autoref{prop:plane}.

\begin{proof}[Proof of \autoref{prop:plane}]
	Suppose, to the contrary, that every affine hyperplane meets $\pi^{-1}(O)$. Fix $\theta$ and $K_0$ as in \autoref{lem:mass}. Choose $0\le f\le1$ smooth and compactly supported, equal to one on a neighborhood of the larger compact set supplied by \autoref{lem:field} for $K_0$. Thus \eqref{eq:field} gives
	\begin{equation}\label{eq:localized-field}
		\int_{\Gamma_{K_0}}\phi
		\le C\int_\Gamma f\bigl(|\nabla\phi|+|A|\phi\bigr).
	\end{equation}
	Put $K=\spt f$ and take the graphs of \autoref{lem:graphs} with $\eps=(\log L)^{-1/4}$.

	For both tests use $\chi=\theta(z/L)\xi_L$, where $0\le\xi_L\le1$ is a fixed smooth cutoff in $\log r/\log L$, equal to one for $r\le L^{1/4}$ and zero for $r\ge L^{1/2}$. The boundary values of $h$ ensure that $\chi$ has compact support in the graph interior.

	For large $L$ the radial transition lies outside $K$, where the graph is minimal. Thus $|\nabla\xi_L|\le C/(r\log L)$ and $|\Delta\xi_L|\le C/(r^2\log L)$. Using $v\dd=dx$ and polar coordinates in the $\R^3$ factor, we bound the radial contribution to \eqref{eq:cutoff} by
	\begin{equation*}
		C(\log L)^{-3/2}\int_{L^{1/4}}^{L^{1/2}}\frac{dr}{r}
		=O((\log L)^{-1/2}).
	\end{equation*}
	For the height factor, $|\nabla z|\le1$ and $\Delta z=Fv$. Since $B_{\sqrt L}$ has volume $O(L^{3/2})$ and $F$ is supported over $K$, this adds at most $C(L^{-3/2}+(\eps/L)^{3/2})$. Young's inequality bounds the mixed term by the same two contributions. Their sum is $o(\eps)$, proving \eqref{eq:cutoff}.

	For the first test, apply \eqref{eq:field} to $K$ with $\phi=v\chi^3$. Over the fixed enlargement of $K$ on the right, $v\dd=dx$ gives bounded weighted area and $\xi_L=1$ gives $|\nabla\chi|\le C/L$. Since $|\nabla v|=v|\nabla\log v|$, H\"older's inequality and \eqref{eq:cubic-energy} give
	\begin{equation*}
		\int_{\Gamma_K}v\chi^3\le C\bigl(L^{-1}+\eps^{1/3}\bigr)=o(1).
	\end{equation*}
	It follows from \eqref{eq:unweighted} that $\int_\Gamma\chi^3 f|A|=o(L)$.

	For the second test, take $\phi=\chi^3$ in \eqref{eq:localized-field}. The derivative term is $O(1)$ by \eqref{eq:area}, since $|\nabla\chi|\le C/L$ over $K$. On the other hand, $\chi=\theta(z/L)$ over $K_0$, so \eqref{eq:mass} gives
	\begin{equation*}
		cL\le\int_{\Gamma_{K_0}}\chi^3
		\le C\int_\Gamma\chi^3 f|A|+O(1)=o(L).
	\end{equation*}
	This contradiction proves the proposition.
\end{proof}

We can also interpret the estimates in the preceding proof in terms of the level sets of $h$. Choose $\theta=1$ on $[-1/2,1/2]$. Applying the argument of \autoref{lem:mass} to smooth approximations of the characteristic functions of sublevel sets gives a uniform lower bound for the area in $K_0$ of almost every level between $-L/2$ and $L/2$. On a regular level $S$ we have $|\nabla_\Gamma z|\,|A_S|\le |A|$. Thus the estimate $\int_\Gamma\chi^3 f|A|=o(L)$ and the coarea formula give such a level with $\int_S f|A_S|=o(1)$.

\section{The curvature estimate}\label{sec:weighted}
In this section, we prove \autoref{lem:cubic}. Combining Simons' identity with the equation for $v$, we see that the cubic terms cancel. One of the two remaining nonnegative terms controls $\nabla A$, and the other allows us to remove the weight $v$.

\begin{proof}[Proof of \autoref{lem:cubic}]
	We integrate over $\Gamma$ unless otherwise indicated. Write $u=|A|$, with $A$ the tangential derivative of $\nu$, so $H=\tr A=-F$. Put $g=\langle D_xF,\nu_H\rangle$, differentiating at fixed height. Since $\langle\nabla H,\nabla z\rangle=vg-F_z(1-v^2)$, the vertical component of $\Delta\nu+u^2\nu=\nabla H$ gives
	\begin{equation}\label{eq:jacobi}
		-\Delta v=Vv,\qquad V=u^2+Q-g,\qquad
		Q=\frac{\eps f}{L}(v^{-1}-v).
	\end{equation}
	Notice that $Q\ge 0$ since $F$ is nondecreasing in $z$. By \eqref{eq:pmc} and $|z|\le L$,
	\begin{equation}\label{eq:sources}
		\begin{aligned}
		|H|+|\nabla H|+|g|&\le C\eps\ind_K,\\
		|\hes H|+|\nabla g|&\le C\eps(1+u)\ind_K.
		\end{aligned}
	\end{equation}
	Here $\ind_K$ is evaluated at $x$.

	Next we estimate $\nabla A$. By Kato's inequality the following function is nonnegative.
	\begin{equation*}
		J=\frac{|\nabla A|^2-|\nabla u|^2}{u}\quad (u>0),\qquad J=0\quad (u=0).
	\end{equation*}
	In a principal frame at a point where $u>0$, Cauchy's inequality gives $|\nabla u|^2\le\sum_{i,k} A_{ii;k}^2$. Thus $uJ$ controls the sum of the squares of $A_{ij;k}$ with $i\ne j$. For the remaining entries we use Codazzi and differentiate the trace to get
	\begin{equation*}
		A_{ii;k}=A_{ik;i}\quad(i\ne k),\qquad
		A_{kk;k}=H_{;k}-\sum_{i\ne k}A_{ii;k}.
	\end{equation*}
	Since $\nabla A=0$ almost everywhere on the zero set of $A$, it follows that
	\begin{equation}\label{eq:kato}
		|\nabla A|\le C\bigl(\sqrt{uJ}+|\nabla H|\bigr)
		\quad\text{almost everywhere}.
	\end{equation}

	Simons' identity \cite[Lemma~2.1]{Huisken} reads
	\begin{equation*}
		\tfrac12\Delta u^2=|\nabla A|^2-u^4+
		H\tr(A^3)+\langle A,\hes H\rangle.
	\end{equation*}
	By \eqref{eq:sources}, we have in the sense of distributions
	\begin{equation}\label{eq:simons}
		\Delta u+u^3\ge J-C\eps(1+u^2)\ind_K.
	\end{equation}
	To see this across the zero set, put $u_\lambda=\sqrt{u^2+\lambda^2}$. Since $|\nabla u_\lambda|\le|\nabla u|$, the same calculation gives
	\begin{equation*}
		\Delta u_\lambda+u^2u_\lambda
		\ge (u/u_\lambda)J-C\eps(1+u^2)\ind_K.
	\end{equation*}
	Testing against nonnegative functions and letting $\lambda\downarrow0$ proves both local integrability of $J$ and \eqref{eq:simons}.

	We now estimate $|A|$ and $|\nabla\log v|$ simultaneously. For simplicity, we write $b=|\nabla\log v|$, $\eta=\chi^3$ and set
	\begin{equation*}
		E=\int v\eta(u^3+b^3+J).
	\end{equation*}
	Denote the integral in \eqref{eq:cutoff} by $D$, without yet assuming it is small. Since $|\nabla\eta|\le 3\chi^2|\nabla\chi|$ and $|\Delta\eta|\le C\chi(|\Delta\chi|+|\nabla\chi|^2)$, H\"older's inequality gives
	\begin{equation}\label{eq:errors}
		\int v\bigl((u+b)|\Delta\eta|+(u+b)^2|\nabla\eta|\bigr)
		\le CR,
	\end{equation}
	where $R=E^{1/3}D^{2/3}+E^{2/3}D^{1/3}$.

	Testing \eqref{eq:simons} with $v\eta$ and moving the Laplacian onto the test function, we obtain by \eqref{eq:jacobi}
	\begin{align*}
		\int v\eta(J+Qu)
		&\le C\eps\int_{\Gamma_K}v\eta(1+u^2)+\int v\eta gu\\
		&\quad+\int u\bigl(v\Delta\eta+2\langle\nabla v,\nabla\eta\rangle\bigr).
	\end{align*}
	Here the cubic terms have canceled. Using \eqref{eq:sources}, \eqref{eq:errors} and $|\nabla v|=vb$, we conclude that
	\begin{equation}\label{eq:retained-source}
		\int v\eta(J+Qu)
		\le C\eps\int_{\Gamma_K}v\eta(1+u^2)+CR.
	\end{equation}

	Let us first use the term involving $J$ in \eqref{eq:retained-source}. Projection by $v\dd=dx$ and H\"older's inequality give
	\begin{equation*}
		\eps\int_{\Gamma_K}v\eta(1+u^2+b^2)
		\le C\eps(1+E^{2/3}).
	\end{equation*}
	Thus if $F_0=\eps(1+E^{2/3})+R$, then $\int v\eta J\le CF_0$. By \eqref{eq:kato} and Cauchy's inequality,
	\begin{equation}\label{eq:gradient-a}
		\begin{aligned}
		\int v\eta(u+b)|\nabla A|
		&\le C\left(\int v\eta u(u+b)^2\right)^{1/2}
		\left(\int v\eta J\right)^{1/2}+CF_0\\
		&\le C\sqrt{EF_0}+CF_0.
		\end{aligned}
	\end{equation}
	Here \eqref{eq:sources} and the projection bound control the term involving $|\nabla H|$. Testing \eqref{eq:jacobi} with $\eta u$ and dropping $Q\ge0$ gives
	\begin{equation}\label{eq:estimate-a}
		\int v\eta u^3
		\le\int v\eta b|\nabla A|+CF_0
		\le C\sqrt{EF_0}+CF_0.
	\end{equation}
	This test follows by approximation with $\eta u_\lambda$, using \eqref{eq:errors} for the cutoff term.

	It remains to estimate the integral of $b^3$ with respect to $v\eta\dd$. For this purpose, we use Bochner's formula. Put $w=|\nabla v|=vb$ and $e=\nabla v/w$ where $w>0$. In a frame with first vector $e$, the trace of $\hes v$ on $e^\perp$ is $-vV-e(w)$. Thus
	\begin{align*}
		|\hes v|^2-|\nabla w|^2
		&\ge\frac{(vV+e(w))^2}{n-1}\\
		&\ge\frac{2bw(vV+e(w))-b^2w^2}{n-1}.
	\end{align*}
	The Gauss equation gives $\Ric_\Gamma\ge-Cu^2$ as a quadratic form. Applying Bochner's formula to $v$ and dividing by $w$, we find
	\begin{equation}\label{eq:bochner}
		\Delta w\ge
		\frac{2b(vV+e(w))-vb^3}{n-1}
		-Cu^2w-Vw-ve(V).
	\end{equation}
	This holds distributionally if we set $e=0$ on $\{w=0\}$. Indeed, for $w_\lambda=\sqrt{w^2+\lambda^2}$ the right-hand side is multiplied by $w/w_\lambda$ where $w>0$, since $|\nabla w_\lambda|\le|\nabla w|$. At $w=0$ the Hessian term is nonnegative. For each fixed graph $v$ has a positive lower bound on the support of a test function, so we can pass to the limit by dominated convergence.

	The terms involving the derivative of $Q$ require some care because $Q$ contains $v^{-1}$. By \eqref{eq:jacobi} they combine as
	\begin{equation*}
		-Qw-ve(Q)=-e(vQ)
		=-\frac{\eps}{L}(1-v^2)e(f)+\frac{2\eps f}{L}vw
		\ge-\frac{\eps}{L}|Df|.
	\end{equation*}
	Notice that the last term does not contain the factor $v$. By \eqref{eq:area}, its integral against $\eta$ is $O(\eps)$. For the term containing $e(w)$, the identity $\Delta\log v=-V-b^2$ gives
	\begin{equation*}
		\int\eta b\,e(w)
		=\int\eta w(V+b^2)-\int w\langle\nabla\log v,\nabla\eta\rangle.
	\end{equation*}
	In particular, since $bv=w$, the numerator in \eqref{eq:bochner} gives
	\begin{equation*}
		\int\eta\bigl(2b(vV+e(w))-vb^3\bigr)
		=\int\eta(vb^3+4wV)+O(R).
	\end{equation*}
	We retain the $Q$ term in $V$. Using $|e(u^2)|\le 2u|\nabla A|$ and applying \eqref{eq:sources} and \eqref{eq:errors} to the remaining terms, we obtain
	\begin{equation*}
		\frac{1}{n-1}\int\eta(vb^3+4wQ)
		\le C\int v\eta\bigl(u^2b+u|\nabla A|\bigr)+CF_0.
	\end{equation*}
	Multiplying by $n-1$, we absorb the mixed term using $Cu^2b\le b^3/2+C'u^3$. Dropping the nonnegative term involving $Q$ and applying \eqref{eq:gradient-a} and \eqref{eq:estimate-a} gives
	\begin{equation*}
		\int v\eta b^3\le C\int v\eta u^3+C\sqrt{EF_0}+CF_0
		\le C\sqrt{EF_0}+CF_0.
	\end{equation*}
	Adding the bounds for the three terms in $E$ yields
	\begin{equation*}
		E\le C\sqrt{EF_0}+CF_0\le \tfrac12 E+C'F_0.
	\end{equation*}
	Hence $E\le CF_0$. For every $\delta>0$, Young's inequality gives
	\begin{equation*}
		\eps E^{2/3}+R\le\delta E+C_\delta(\eps^3+D).
	\end{equation*}
	Choosing $\delta$ sufficiently small and using $\eps\le1$, we obtain $E\le C(\eps+D)$. Under \eqref{eq:cutoff}, $D=o(\eps)$, so $E=O(\eps)$ and $R=o(\eps)$. This proves \eqref{eq:cubic-energy}.

	Finally, to prove \eqref{eq:unweighted}, we go back to \eqref{eq:retained-source} and use the term involving $Qu$. The identity $vQ=(\eps f/L)(1-v^2)$ gives
	\begin{align*}
		\frac1L\int\eta fu
		&=\frac1\eps\int v\eta Qu+\frac1L\int\eta fv^2u\\
		&\le C\int_{\Gamma_K}v\eta(1+u^2)
		+\frac{CR}{\eps}+\frac{C}{L}E^{1/3}.
	\end{align*}
	Indeed, $v^2\le v$ and $\int_{\Gamma_K}v\le\operatorname{vol}(K)$ give the last bound by H\"older's inequality. Similarly, $\int_{\Gamma_K}v\eta u^2\le CE^{2/3}=o(1)$. Since $R/\eps=o(1)$, we obtain \eqref{eq:unweighted}. This finishes the proof.
\end{proof}

\printbibliography

\end{document}